\documentclass[11pt]{amsart}
\usepackage[margin=1in]{geometry}
\usepackage{amsmath,amssymb,amsthm}
\usepackage{tikz}
\usepackage{placeins}
\usepackage{needspace}
\usetikzlibrary{arrows.meta}
\usepackage[colorlinks=true,linkcolor=blue,citecolor=blue,urlcolor=blue]{hyperref}
\newtheorem{theorem}{Theorem}[section]
\newtheorem{proposition}[theorem]{Proposition}
\newtheorem{lemma}[theorem]{Lemma}
\newtheorem{corollary}[theorem]{Corollary}
\theoremstyle{definition}\newtheorem{definition}[theorem]{Definition}
\theoremstyle{remark}\newtheorem{remark}[theorem]{Remark}
\newcommand{\R}{\mathbb R}
\newcommand{\one}{\mathbf1}
\newcommand{\cR}{\mathcal R}
\newcommand{\cD}{\mathcal D}
\title{Failure of the $\Delta$ condition and uniform $A_1$ decomposition for rectangles}
\author[M. Nielsen]{Morten Nielsen}
\address{Department of Mathematical Sciences, Aalborg University,
DK-9220 Aalborg {\O}st, Denmark}
\email{mnielsen@math.aau.dk}
\author[H. \v{S}iki\'{c}]{Hrvoje \v{S}iki\'{c}}
\address{Department of Mathematics, Faculty of Science, University of Zagreb,
HR-10000 Zagreb, Croatia}
\email{hsikic@math.hr}
\subjclass[2020]{Primary 42B25; Secondary 42B35}
\keywords{Strong maximal operator, Muckenhoupt weights, rectangle basis,
iterated maximal functions, $A_1$ decomposition, $\Delta$ condition}
\hypersetup{
  pdftitle={Failure of the Delta condition and uniform A1 decomposition for rectangles},
  pdfauthor={Morten Nielsen and Hrvoje \v{S}iki\'{c}},
  pdfkeywords={Strong maximal operator, Muckenhoupt weights, rectangle basis,
    iterated maximal functions, A1 decomposition, Delta condition}
}
\begin{document}
\begin{abstract}
For every $d\ge2$ and $A\ge2$, we construct on $\R^d$ and $\mathbb T^d$
a weight $\Omega_A$ with rectangle $A_1$ characteristic at most $A$ and
$(2/5)A^\delta\le r_M(\Omega_A^\delta)\le A^\delta$ for all $0<\delta\le1$,
where $r_M$ measures the exponential growth of the strong maximal
iterates relative to their input. The construction uses recursively transposed
lacunary combs whose indicators have small maximal iterates on a testing
square until a prescribed step, when a lower bound appears. We periodize
and rescale the planar seeds for the torus and extend the weights
constantly in the remaining coordinates. Consequently, rectangles on
both domains fail the $\Delta$ condition and the uniform
$A_1$-decomposition property. The rectangular Garnett--Jones theorem
yields uniform $A_2$ decomposition on $\R^d$, and periodic averaging
gives the torus result.
\end{abstract}
\maketitle
\enlargethispage{2pt}

\section{Introduction}\label{sec:intro}
The basis of cubes has both the $A_1$- and $A_2$-decomposition
properties. The $A_1$ property follows from the Coifman--Rochberg theorem
\cite{CR}, as shown in \cite[Example~3.3]{NS}. Together with Jones
factorization, $A_1$ decomposition gives $A_2$ decomposition. We proved
this implication on structured Muckenhoupt bases in
\cite[Proposition~3.2]{NS}. At the time we knew of no example in which
the converse fails \cite[Section~4]{NS}.

In this paper we show that axis-parallel rectangles separate the two properties on
$\R^d$ and $\mathbb T^d$ for every $d\ge2$. In \cite[Theorem~3.5]{NS} we
related $A_2$ decomposition to the upper estimate in the Garnett--Jones
distance theorem. The rectangular distance estimate
\cite{NSRectangles} yields uniform $A_2$ decomposition on $\R^d$, and
periodic averaging gives the torus result. To prove failure of uniform
$A_1$ decomposition, we refine Soria's construction \cite{Soria} so that
a lower bound appears at any prescribed iterate $m\ge2$ while all earlier
full iterates stay small on the same testing square. Assembling these
finite examples gives a family of $A_1$ weights for which, at every
fixed exponent $0<\delta\le1$, the $A_1$ characteristic required
of the factor $u$ in a decomposition $w^\delta=u\varphi$ with
$\varphi,\varphi^{-1}\in L^\infty$ grows without bound.

In the same 2019 paper, we introduced the $\Delta$ condition and proved
its equivalence to the $A_1$-decomposition property
\cite[Definition~4.1 and Theorem~4.3]{NS}. This equivalence connects
uniform decomposition to the growth of the strong maximal iterates.
Our construction gives a quantitative obstruction to both properties.

Soria \cite{Soria} disproved the rectangular analogue of the
Coifman--Rochberg theorem, answering a question posed by Garc\'{\i}a-Cuerva
and Rubio de Francia \cite[p.~472]{GCRF}. For each $N$, Soria takes the
sum of the indicators of unit squares with lower-left corners
$(k,\lfloor2^k/k\rfloor)$, $1\le k\le N$, with coefficients $2^k$.
On $[0,1]^2$, the strong maximal function of this sum stays uniformly
bounded in $N$. Applying the strong maximal operator to any fixed
positive power of that maximal function gives a lower bound on
$[0,1]^2$ that tends to infinity as $N\to\infty$.

\subsection{Setting and definitions}\label{subsec:setting}
Fix a positive integer $d$. Let $\cD$ be either $\R^d$ or
$\mathbb T^d=(\R/\mathbb Z)^d$, and let $\cR_\cD$ consist of products of
bounded intervals of positive length
in $\R^d$, or products of arcs of positive length in $\mathbb T^d$,
respectively. We allow the whole circle as an arc. For $R\in\cR_\cD$ write
$\langle h\rangle_R=|R|^{-1}\int_R h$ and $h_R=\langle h\rangle_R$.
The uncentered strong maximal operator is
\[
 Mh(x)=\sup_{\substack{R\in\cR_\cD\\R\ni x}}\langle |h|\rangle_R.
\]
Write $M^{(0)}h=h$ and $M^{(m+1)}h=M(M^{(m)}h)$.
A weight is a locally integrable function that is positive and finite almost
everywhere. The classes $A_1(\cR_\cD)$ and $A_2(\cR_\cD)$ consist of weights
with finite characteristics
\[
 [w]_{A_1}=\left\|\frac{Mw}{w}\right\|_\infty,\qquad
 [w]_{A_2}=\sup_{R\in\cR_\cD}\langle w\rangle_R\langle w^{-1}\rangle_R,
\]
respectively.

We use the following definitions from \cite[Definitions~3.1 and~4.1]{NS}.

\begin{definition}\label{def:decomposition}
\leavevmode
\begin{enumerate}
\item For $p=1,2$, the \emph{$A_p$-decomposition property} holds if there
are constants $0<\delta\le1$ and $C<\infty$ such that each $w\in A_p(\cR_\cD)$
admits a factorization $w^\delta=u\varphi$ with $u\in A_p(\cR_\cD)$,
$[u]_{A_p}\le C$, and $\varphi,\varphi^{-1}\in L^\infty(\cD)$.
The $L^\infty$ bounds on $\varphi$ and $\varphi^{-1}$ may depend on $w$.
\item The \emph{$\Delta$ condition} holds if there are constants
$\Lambda\in\mathbb N$ and $0<\delta\le1$ such that for every $w\in A_1(\cR_\cD)$
there is a threshold $m_0(w)$ with
\[
 M^{(m)}(w^\delta)\le \Lambda^m w^\delta \qquad(m\ge m_0(w)).
\]
\end{enumerate}
\end{definition}

The $\Delta$ condition and $A_1$ decomposition are closely related to the
growth of the maximal iterates relative to their input. For $v\in A_1(\cR_\cD)$ define
\begin{equation}\label{eq:radius}
 G_m(v)=\left\|\frac{M^{(m)}v}{v}\right\|_\infty,\qquad
 r_M(v)=\lim_{m\to\infty}G_m(v)^{1/m}
        =\inf_{m\ge1}G_m(v)^{1/m}.
\end{equation}
Since $v\le Mv\le[v]_{A_1}v$, we have $1\le G_m(v)\le[v]_{A_1}^m$.
Monotonicity and homogeneity give $G_{m+n}(v)\le G_m(v)G_n(v)$, so
Fekete's lemma applied to $\log G_m(v)$ gives the limit in \eqref{eq:radius}.
Jensen's inequality gives $M(v^\delta)\le[v]_{A_1}^\delta v^\delta$ for
$0<\delta\le1$, so \eqref{eq:radius} applies to these powers.

\subsection{Main results}\label{subsec:results}

\begin{theorem}\label{thm:main}
Let $d\ge2$ and let $\cD=\R^d$ or $\cD=\mathbb T^d$. Let $M$ be the
strong maximal operator on $\cD$. For every real $A\ge2$ there is a weight
$\Omega_A\in A_1(\cR_\cD)$, independent of $\delta$, such that
$[\Omega_A]_{A_1}\le A$ and
\begin{equation}\label{eq:main}
 \frac25 A^\delta\le r_M(\Omega_A^\delta)\le A^\delta
 \qquad(0<\delta\le1).
\end{equation}
\end{theorem}

The upper bound in \eqref{eq:main} follows from Jensen's inequality and
holds for every weight with $A_1$ characteristic at most $A$. The content
of the theorem is the lower bound.

The growth rate is invariant under multiplication by positive bounded factors
with bounded reciprocals. This yields the quantitative obstruction to
$A_1$ decomposition.

\begin{lemma}\label{lem:comparable}
Let $u\in A_1(\cR_\cD)$ and let $\varphi$ be a measurable function with
$c_1\le\varphi\le c_2$ for constants $0<c_1\le c_2<\infty$. Then
$v=u\varphi$ belongs to $A_1(\cR_\cD)$, and
\[
 G_m(v)\le\frac{c_2}{c_1}\,G_m(u)\quad(m\ge1),\qquad
 r_M(v)=r_M(u)\le[u]_{A_1}.
\]
\end{lemma}
\begin{proof}
Monotonicity and homogeneity of the iterates give
\[
 M^{(m)}v\le c_2M^{(m)}u\le c_2G_m(u)\,u\le\frac{c_2}{c_1}\,G_m(u)\,v.
\]
The case $m=1$ shows that $v\in A_1(\cR_\cD)$. Taking $m$-th roots and
letting $m\to\infty$ gives $r_M(v)\le r_M(u)$. Since $u=v\varphi^{-1}$,
exchanging the roles of $u$ and $v$ gives equality. Finally, the infimum
formula in \eqref{eq:radius} gives $r_M(u)\le G_1(u)=[u]_{A_1}$.
\end{proof}

\begin{corollary}\label{cor:failure}
Let $d\ge2$ and let $\cD=\R^d$ or $\cD=\mathbb T^d$.
\begin{enumerate}
\item Let $A\ge2$ and $0<\delta\le1$, and let $\Omega_A$ be the weight
of Theorem~\ref{thm:main}. If $\Omega_A^\delta=u\varphi$ with
$u\in A_1(\cR_\cD)$ and $\varphi,\varphi^{-1}\in L^\infty(\cD)$, then
$[u]_{A_1}\ge\frac25A^\delta$.
\item The rectangle basis on $\cD$ fails the $A_1$-decomposition property
and the $\Delta$ condition.
\end{enumerate}
\end{corollary}
\begin{proof}
For the first assertion, $\varphi>0$ almost everywhere because
$\Omega_A^\delta$ and $u$ are positive almost everywhere.
Lemma~\ref{lem:comparable} and \eqref{eq:main} then give
\[
 [u]_{A_1}\ge r_M(u)=r_M(\Omega_A^\delta)\ge\tfrac25A^\delta.
\]
If the $A_1$-decomposition property held with constants $\delta$ and $C$,
we could apply it to $w=\Omega_A$ with $A$ chosen so that
$(2/5)A^\delta>C$, contradicting the first assertion. If the $\Delta$
condition held with constants $\Lambda$ and $\delta$, then
$G_m(w^\delta)\le\Lambda^m$ for all sufficiently large $m$, hence
$r_M(w^\delta)\le\Lambda$. Taking $w=\Omega_A$ with
$(2/5)A^\delta>\Lambda$ contradicts \eqref{eq:main}.
\end{proof}

Since $[\Omega_A^\delta]_{A_1}\le A^\delta$, the trivial factorization
$u=\Omega_A^\delta$ shows that the first assertion of
Corollary~\ref{cor:failure} is optimal up to an absolute factor.

The rectangular distance theorem \cite{NSRectangles} gives the following
positive result, proved in Section~\ref{sec:a2}.

\begin{proposition}\label{prop:a2-decomposition}
For every integer $d\ge1$, the rectangle bases on $\R^d$ and $\mathbb T^d$
have the $A_2$-decomposition property, with constants depending only on $d$.
\end{proposition}

\begin{remark}\label{rem:a1-a2}
Both the $A_1$- and $A_2$-decomposition properties hold for cubes on
$\R^d$ and $\mathbb T^d$. For rectangles on either domain with $d\ge2$,
the $A_2$-decomposition property holds and the $A_1$-decomposition
property fails. Section~\ref{subsec:cubes-rectangles} gives the cube
argument and explains how Jones factorization relates the two properties.
\end{remark}

\subsection{Organization of the paper}
\label{subsec:outline}

The paper is organized as follows. Section~\ref{sec:assembly} reduces
Theorem~\ref{thm:main} to the existence of finite seeds
(Proposition~\ref{prop:seeds}) and assembles the weights, first on $\R^2$
and then on $\mathbb T^2$ by periodizing and rescaling the Euclidean
seeds. Section~\ref{subsec:dimension} extends the planar weights to every
$d\ge2$. Section~\ref{sec:geometry} constructs the seeds by recursively
transposing lacunary combs and estimates alternating compositions of the
coordinate maximal operators applied to them.
Section~\ref{sec:bridge} passes from these compositions to full maximal
iterates and completes the proof of Proposition~\ref{prop:seeds}.
Section~\ref{sec:a2} proves Proposition~\ref{prop:a2-decomposition} and
compares decomposition for cubes and rectangles.
Section~\ref{sec:equivalence} gives the full proof of the equivalence of
the $\Delta$ condition and $A_1$ decomposition on both domains.

Throughout the paper, assertions about functions are understood almost
everywhere. In arguments involving coordinate sections, we use Fubini's
theorem and essential suprema. Countable families of intervals with
rational endpoints allow us to choose common null sets.

\section{Finite seeds and assembly}\label{sec:assembly}
In the constructions below, write $\cR=\cR_{\R^2}$ and use $M$ for its
maximal operator unless the domain is specified otherwise.
Put $Q=[0,1]^2$. The following proposition provides finite \emph{seeds}:
indicators whose maximal iterates remain small on $Q$ until a prescribed
step and are bounded below at the next one.
\begin{proposition}\label{prop:seeds}
For every real $A\ge2$ and integer $m\ge2$ there is an indicator $f_m=f_{A,m}$ of a
finite union of rectangles of positive measure such that on $Q$,
\begin{equation}\label{eq:seeds}
 f_m=0,\qquad M^{(k)}f_m\le A^{-m}\quad(1\le k<m),\qquad
 M^{(m)}f_m\ge(2/5)^m.
\end{equation}
\end{proposition}
The proof occupies Sections~\ref{sec:geometry} and~\ref{sec:bridge}.
Section~\ref{sec:geometry} constructs $f_m$ and studies alternating
compositions of the two coordinate maximal operators applied to it. The
words of length at most $m-1$ with the horizontal operator outermost are
small on the vertical strip $[0,1]\times\R$, and one word of length $m$
is bounded below on $Q$. Section~\ref{sec:bridge} transfers the smallness
to the full iterates $M^{(k)}f_m$, $k<m$.

In this section we show how the seeds imply Theorem~\ref{thm:main}. We
first treat $\R^2$ and $\mathbb T^2$, then extend the planar result to
all $d\ge2$. We begin with the Rubio de Francia majorant
\cite{Rubio,CU}.

\begin{lemma}\label{lem:majorant}
Let $M$ be the strong maximal operator on $\cD=\R^2$ or $\cD=\mathbb T^2$.
Let $A\ge2$, and let $0\le f\le1$ be nonzero on a set of positive measure.
Then
\[
 S_Af=\sum_{k=0}^\infty A^{-k}M^{(k)}f
\]
satisfies $f\le S_Af\le(1-A^{-1})^{-1}$, $S_Af>0$ everywhere, and
$M(S_Af)\le AS_Af$. In particular, $S_Af\in A_1(\cR_\cD)$ and
$[S_Af]_{A_1}\le A$.
\end{lemma}
\begin{proof}
Every iterate lies between zero and one, so the series converges and
$f\le S_Af\le(1-A^{-1})^{-1}$. It is positive everywhere: every point lies
in a rectangle capturing positive mass of $f$, and hence
$Mf>0$. For a rectangle $R\ni x$, Tonelli's theorem gives
\[
 \frac1{|R|}\int_R S_Af
 =\sum_{k=0}^\infty A^{-k}\frac1{|R|}\int_RM^{(k)}f
 \le\sum_{k=0}^\infty A^{-k}M^{(k+1)}f(x).
\]
Taking the supremum over $R\ni x$ and shifting the index yields
\[
 M(S_Af)\le\sum_{k=0}^\infty A^{-k}M^{(k+1)}f
 =A(S_Af-f)\le AS_Af.\qedhere
\]
\end{proof}

\subsection{Euclidean assembly}\label{subsec:euclid}

\begin{proof}[Proof of Theorem~\ref{thm:main} on $\R^2$]
\emph{The finite weights.} Fix $A\ge2$.
For each $m\ge2$, take the seed $f_m$ from
Proposition~\ref{prop:seeds} and set $w_m=S_Af_m$. By
Lemma~\ref{lem:majorant}, $w_m\ge f_m$ and $Mw_m\le Aw_m$. On $Q$, the term $k=0$ vanishes.
For $1\le k<m$, use the bound $M^{(k)}f_m\le A^{-m}$ from
\eqref{eq:seeds}; for $k\ge m$, use $M^{(k)}f_m\le1$. We obtain
\begin{equation}\label{eq:small-weight}
 w_m\le A^{-m}\sum_{k=1}^{m-1}A^{-k}
            +\sum_{k=m}^\infty A^{-k}
 \le\frac{A+1}{A-1}A^{-m}\le3A^{-m}\quad\hbox{on }Q.
\end{equation}
The last two inequalities evaluate the geometric sums and use $A\ge2$.

\emph{Countable assembly.} Choose $m_j=j^2+2$ for $j\ge1$. The
exponents $m_j$ must grow faster than $j$, so that the weights $2^{-j}$
below are negligible after taking $m_j$th roots: we need
$j/m_j\to0$. Put
\[
 v_j=A^{m_j}w_{m_j},\qquad
 \Omega_A=\sum_{j=1}^\infty2^{-j}v_j.
\]
Scaling preserves the $A_1$ inequality, and \eqref{eq:small-weight} gives
$v_j\le3$ on $Q$. Hence
\[
 (v_j)_Q\le3,\qquad Mv_j\le Av_j.
\]
To verify local integrability of the sum, fix a bounded cube
$\widetilde Q\supset Q$. For almost every $x\in Q$,
\[
 (v_j)_{\widetilde Q}\le Mv_j(x)\le Av_j(x).
\]
Averaging over $x\in Q$ gives
$(v_j)_{\widetilde Q}\le A(v_j)_Q\le3A$. Hence Tonelli's theorem implies
\[
 \int_{\widetilde Q}\Omega_A
 =\sum_{j=1}^\infty2^{-j}\int_{\widetilde Q}v_j
 \le 3A|\widetilde Q|.
\]
Every bounded set is contained in such a cube. Thus $\Omega_A$ is
locally integrable and finite almost everywhere.
Applying Tonelli on each averaging rectangle, as in the proof of
Lemma~\ref{lem:majorant}, gives
\[
 M\Omega_A\le\sum_{j=1}^\infty2^{-j}Mv_j\le A\Omega_A.
\]
Finally, $\Omega_A\ge v_1/2>0$, so $\Omega_A\in A_1(\cR)$ and
$[\Omega_A]_{A_1}\le A$.

\emph{Growth of the powers.} Fix $0<\delta\le1$. The power
$\Omega_A^\delta$ is locally integrable,
since $\Omega_A^\delta\le1+\Omega_A$. Jensen's inequality on each
rectangle gives
\[
 M(\Omega_A^\delta)\le(M\Omega_A)^\delta
 \le A^\delta\Omega_A^\delta.
\]
Iteration yields $G_m(\Omega_A^\delta)\le A^{m\delta}$, proving the
upper bound in \eqref{eq:main}.

For the lower bound, each summand in the construction gives globally
\[
 \Omega_A\ge2^{-j}A^{m_j}w_{m_j}
             \ge2^{-j}A^{m_j}f_{m_j}.
\]
Since $f_{m_j}$ is an indicator, $f_{m_j}^\delta=f_{m_j}$, and therefore
\[
 \Omega_A^\delta\ge2^{-j\delta}A^{m_j\delta}f_{m_j}.
\]
Monotonicity and positive homogeneity of the maximal iterates, together
with \eqref{eq:seeds}, imply on $Q$
\[
 M^{(m_j)}(\Omega_A^\delta)
 \ge2^{-j\delta}A^{m_j\delta}M^{(m_j)}f_{m_j}
 \ge2^{-j\delta}\bigl((2/5)A^\delta\bigr)^{m_j}.
\]

Since every $v_j\le3$ almost everywhere on $Q$ and $\sum_j2^{-j}=1$,
we have $\Omega_A\le3$ almost everywhere on $Q$. Thus on $Q$,
\[
 \frac{M^{(m_j)}(\Omega_A^\delta)}{\Omega_A^\delta}
 \ge3^{-\delta}2^{-j\delta}
             \bigl((2/5)A^\delta\bigr)^{m_j}.
\]
Since $Q$ has positive measure, the same lower bound holds for
$G_{m_j}(\Omega_A^\delta)$. Taking $m_j$th roots, we obtain
\[
 G_{m_j}(\Omega_A^\delta)^{1/m_j}
 \ge3^{-\delta/m_j}2^{-j\delta/m_j}(2/5)A^\delta.
\]
Because $m_j=j^2+2$, both $1/m_j$ and $j/m_j$ tend to zero.
The two prefactors thus tend to one. Since the limit in
\eqref{eq:radius} exists, it agrees with the limit along $m_j$. We conclude that
$r_M(\Omega_A^\delta)\ge(2/5)A^\delta$.
The construction of $\Omega_A$ used only $A$ and the seeds $f_m$,
so the same weight works for every $0<\delta\le1$.
\end{proof}

\subsection{Periodization and assembly on the torus}\label{subsec:torus}

For $L>0$ let $\mathbb T_L=\R/L\mathbb Z$, and let $M_L$ be the
strong maximal operator on $\mathbb T_L^2$. We identify functions on
$\mathbb T_L^2$ with their periodic lifts when testing on subsets of $\R^2$.

Convergence of each fixed iterate preserves the seed estimates after
periodization, and the vanishing normalized mass lets us control later
summands on the testing squares of earlier ones.

\begin{lemma}\label{lem:periodization}
Let $0\le f\le1$ have bounded support on $\R^2$. For $L$ large enough that
the support fits inside $(-L/2,L/2)^2$, let $f_L$ be its periodization.
For every compact $K\subset\R^2$ and every fixed $k\ge0$,
\[
 \lim_{L\to\infty}\|M_L^{(k)}f_L-M^{(k)}f\|_{L^\infty(K)}=0.
\]
Also, for every $A>1$,
\[
 \lim_{L\to\infty}\frac1{L^2}
 \int_{\mathbb T_L^2}\sum_{k=0}^\infty A^{-k}M_L^{(k)}f_L=0.
\]
\end{lemma}
\begin{proof}
Let $M_1$ denote the uncentered maximal operator on $\R$ and $H_L$ the
one on $\mathbb T_L$. The proof has four steps.

\emph{Step 1: product majorants.} Choose bounded intervals $I_1,I_2$ with
$f\le\one_{I_1}\otimes\one_{I_2}$, and let $L>\max_i|I_i|$, so that the
projection $I_{i,L}$ of $I_i$ to $\mathbb T_L$ is an arc of length
$|I_i|$. For $i=1,2$ put
\[
 a_{i,k}=M_1^{(k)}\one_{I_i},\qquad
 a_{i,k,L}=H_L^{(k)}\one_{I_{i,L}}.
\]
On nonnegative products of one-variable functions the strong maximal
operator acts separately on the factors, since the two intervals in the
supremum may be chosen independently. Hence
\[
 M^{(k)}f\le a_{1,k}\otimes a_{2,k},\qquad
 M_L^{(k)}f_L\le a_{1,k,L}\otimes a_{2,k,L}.
\]
All four factors are at most $1$. Moreover, with length measure and a
constant $C$ independent of $L$,
\begin{equation}\label{eq:factor-l2}
 \|a_{i,k}\|_{L^2(\R)}\le C^k|I_i|^{1/2},\qquad
 \|a_{i,k,L}\|_{L^2(\mathbb T_L)}\le C^k|I_i|^{1/2}.
\end{equation}
On the line this is the bound $\|M_1\|_{2\to2}\le\sqrt{24}$ established in
the proof of Lemma~\ref{lem:line}, which does not depend on the present
section. On the circle, let $\widetilde a$ be the periodic lift of a
nonnegative function $a$ on $\mathbb T_L$. Arcs have length at most $L$,
so every arc through a point $x\in[0,L)$ lifts to an interval through $x$
inside $[-L,2L]$. Therefore
\[
 H_La(x)\le M_1\bigl(\widetilde a\,\one_{[-L,2L]}\bigr)(x)
 \quad(x\in[0,L)),\qquad
 \|H_La\|_{L^2(\mathbb T_L)}\le\sqrt{24}\,\sqrt3\,\|a\|_{L^2(\mathbb T_L)},
\]
and \eqref{eq:factor-l2} holds with $C=\sqrt{72}$.

\emph{Step 2: rectangles with a long side.} Let $S>0$ and let $I\times J$
be an averaging rectangle, on either domain, with a side longer than $S$;
say $|I|>S$. By Step~1, the average of the $k$-th iterate over
$I\times J$ is at most the product of the averages of the two factors.
Bounding the second factor by $1$ and using Cauchy--Schwarz and
\eqref{eq:factor-l2} for the first, the average is at most
\[
 |I|^{-1/2}C^k|I_1|^{1/2}\le C_{f,k}S^{-1/2},\qquad
 C_{f,k}=C^k\max_i|I_i|^{1/2}.
\]
The constant $C_{f,k}$ is independent of $L$ and $S$.

\emph{Step 3: convergence on compact sets.} We argue by induction on $k$.
For $k=0$ the lift of $f_L$ agrees with $f$ on $K$ once $L$ is large. For
the induction step fix $S$ and take $L>S$. Rectangles through a point of
$K$ with both sides at most $S$ are the same for the two suprema after
lifting, and they lie in $K+[-S,S]^2$. The difference of the suprema
over these rectangles is bounded by the $L^\infty$ difference of the
$k$-th iterates there. Allowing the remaining rectangles increases either
supremum by at most the bound of Step~2. Consequently,
\begin{align*}
 &\|M_L^{(k+1)}f_L-M^{(k+1)}f\|_{L^\infty(K)}\\
 &\qquad\le
 \|M_L^{(k)}f_L-M^{(k)}f\|_{L^\infty(K+[-S,S]^2)}
 + C_{f,k}S^{-1/2}.
\end{align*}
For fixed $S$, the first term tends to zero by the induction hypothesis
as $L\to\infty$. Then letting $S\to\infty$ proves the first assertion.

\emph{Step 4: the mass bound.} By Step~1 and Cauchy--Schwarz on each
circle, the normalized mean of the $k$-th torus iterate is at most
\[
 \frac1{L^2}\prod_{i=1}^2L^{1/2}\|a_{i,k,L}\|_{L^2(\mathbb T_L)}
 \le\frac{C^{2k}(|I_1||I_2|)^{1/2}}{L}.
\]
For fixed $k$ this tends to zero, and all the normalized means are at
most $1$. Dominated convergence for the series $\sum_{k\ge0}A^{-k}$ gives
the second assertion.
\end{proof}

\begin{proof}[Proof of Theorem~\ref{thm:main} on $\mathbb T^2$]
Fix $A\ge2$. Write $M_{\mathbb T}$ for the strong maximal operator on
the unit torus, and use $S_A$ with this operator.

\emph{Rescaled seeds.} For each $m\ge2$, let $f_{m,L}$ be the
periodization of the Euclidean seed $f_m$ from
Proposition~\ref{prop:seeds}. Rescale $\mathbb T_L^2$ to $\mathbb T^2$
and put
\[
 g_{m,L}(x)=f_{m,L}(Lx),\qquad Q_L=[0,1/L]^2.
\]
Dilation carries products of arcs and their normalized averages to those
on the unit torus, so
$M_{\mathbb T}^{(k)}g_{m,L}(x)=M_L^{(k)}f_{m,L}(Lx)$. By \eqref{eq:seeds}
and the first assertion of Lemma~\ref{lem:periodization}, applied with
$K=Q$ and $k\le m$, there is $L(m)$ such that for all $L\ge L(m)$, on
$Q_L$,
\begin{equation}\label{eq:torus-seeds}
 g_{m,L}=0,\qquad
 M_{\mathbb T}^{(k)}g_{m,L}\le2A^{-m}\quad(1\le k<m),\qquad
 M_{\mathbb T}^{(m)}g_{m,L}\ge\tfrac12(2/5)^m .
\end{equation}
Set $v_{m,L}=A^mS_A g_{m,L}$. By Lemma~\ref{lem:majorant},
$v_{m,L}$ is bounded, $[v_{m,L}]_{A_1}\le A$, and
$v_{m,L}\ge A^m g_{m,L}$. The bound on the early iterates and the
geometric tail give, on $Q_L$ and for $L\ge L(m)$,
\[
 v_{m,L}\le2\sum_{k=1}^{m-1}A^{-k}
               +\sum_{k=m}^\infty A^{m-k}
 \le\frac{A+2}{A-1}\le4.
\]
For each fixed $m$, the second assertion of
Lemma~\ref{lem:periodization} gives
$\|v_{m,L}\|_{L^1(\mathbb T^2)}\to0$ as $L\to\infty$.

\emph{Choice of the terms.} In the Euclidean proof all seeds share the
testing square $Q$, on which every term of the sum is bounded by $3$.
On the unit torus the testing square depends on the chosen period.
On each square we control earlier terms by their suprema and later
terms by their total masses. At stage $j\ge1$, suppose that $m_i$, $L_i$,
$v_i=v_{m_i,L_i}$ and $Q_i=Q_{L_i}$ have been chosen for $i<j$, and put
\[
 \Pi_{j-1}=\Bigl\|1+\sum_{i<j}v_i\Bigr\|_\infty<\infty.
\]
Choose first an integer $m_j$ and then $L_j$ such that
\begin{enumerate}
\item[\textup{(i)}] $m_j\ge2$, $m_j>m_{j-1}$ if $j\ge2$, and
$\log\Pi_{j-1}\le m_j/j$;
\item[\textup{(ii)}] $L_j\ge L(m_j)$, so that \eqref{eq:torus-seeds}
holds for $g_j=g_{m_j,L_j}$ on $Q_j=Q_{L_j}$;
\item[\textup{(iii)}]
$\|v_{m_j,L_j}\|_1\le 2^{-j}\min\bigl(\{1\}\cup\{|Q_i|:i<j\}\bigr)$.
\end{enumerate}
Set $v_j=v_{m_j,L_j}$.
Condition (i) makes the earlier terms negligible after taking $m_j$-th
roots, condition (ii) provides the lower bound on $Q_j$, and condition
(iii) makes every later term small on average on each earlier square.

\emph{The weight.} Put $\Omega_A=1+\sum_{j\ge1}v_j$. It is integrable by
(iii). Tonelli's theorem applied on each rectangle gives
$M_{\mathbb T}\Omega_A\le A\Omega_A$, as in the Euclidean assembly.

\emph{Growth of the powers.} Fix $j$. For every $i>j$, condition (iii)
for $v_i$ gives $\|v_i\|_1\le 2^{-i}|Q_j|$. Thus
\[
 \frac{1}{|Q_j|}\int_{Q_j}\sum_{i>j}v_i
 \le \frac{1}{|Q_j|}\sum_{i>j}\|v_i\|_1
 \le \sum_{i>j}2^{-i}=2^{-j}.
\]
By Chebyshev's inequality, the tail $\sum_{i>j}v_i$ is at most
$2^{1-j}\le1$ on a subset of $Q_j$ of measure at least $|Q_j|/2$.
The preceding terms together with the constant are bounded by
$\Pi_{j-1}$, and $v_j\le4$ on $Q_j$. Thus $\Omega_A\le\Pi_{j-1}+5$ on
this subset.
Since $g_j$ is an indicator and $\Omega_A\ge A^{m_j}g_j$, the lower bound
in \eqref{eq:torus-seeds} gives on this subset
\[
 \frac{M_{\mathbb T}^{(m_j)}(\Omega_A^\delta)}{\Omega_A^\delta}
 \ge\frac{((2/5)A^\delta)^{m_j}}
          {2(\Pi_{j-1}+5)^\delta}
 \qquad(0<\delta\le1).
\]
The denominator tends to $1$ after taking $m_j$-th roots, since
$1\le\Pi_{j-1}+5\le6\Pi_{j-1}$ and $\log \Pi_{j-1}\le m_j/j$ by (i). By
\eqref{eq:radius} this proves the lower bound in \eqref{eq:main}. The
upper bound follows from Jensen's inequality and $[\Omega_A]_{A_1}\le A$.
The choices of $m_j$ and $L_j$ are independent of $\delta$.
\end{proof}

\subsection{Extension to higher dimensions}\label{subsec:dimension}

\begin{proof}[Completion of the proof of Theorem~\ref{thm:main}]
Let $d>2$ and let $S$ be either $\R$ or $\mathbb T$. Write $M_j$ for
the strong maximal operator on $S^j$ for $j=2,d$. If $F$ is nonnegative
and locally integrable on $S^2$, put $\widetilde F(x)=F(x_1,x_2)$ on
$S^d$. For any rectangle $I_1\times\cdots\times I_d$ in $S^d$,
its average of $\widetilde F$ is the average of $F$ over
$I_1\times I_2$, since the lengths of the remaining sides cancel.
Every planar rectangle through $(x_1,x_2)$ can be completed to a
rectangle through $x$, so taking suprema gives
\[
 M_d\widetilde F=\widetilde{M_2F}.
\]
For the planar weight $\Omega_A$, take its extension
$\widetilde{\Omega_A}$ as the weight on $S^d$. The identity preserves
its $A_1$ characteristic. Iterating it on the powers gives
$M_d^{(m)}((\widetilde{\Omega_A})^\delta)
=\widetilde{M_2^{(m)}(\Omega_A^\delta)}$. The growth quotients therefore
have the same essential suprema in both dimensions, so the bounds
in \eqref{eq:main} hold on $S^d$ as well.
\end{proof}

\section{Alternating combs and the lifting estimate}\label{sec:geometry}
This section constructs the finite unions used as seeds in
Proposition~\ref{prop:seeds} and estimates alternating compositions of
the two coordinate maximal operators. These compositions interact well
with the transposition built into the construction. The argument has
three parts. Proposition~\ref{prop:arrival} gives the lower bound, for
every choice of the parameters. Lemma~\ref{lem:lift} is the core
estimate: one application of the comb operator costs one letter, in the
sense that smallness of the alternating composition of length $r$ on the
vertical strip $[0,1]\times\R$ for a function $g$ implies smallness of
the composition of length $r+1$ for the comb built from $g$.
Proposition~\ref{prop:profiles} iterates this estimate. In
Section~\ref{sec:bridge}, each replacement of a full maximal operator
by a coordinate letter takes a square root, so $j$ replacements give
the cumulative exponent $2^{-j}$. We absorb this loss by choosing the
profile tolerance in Proposition~\ref{prop:profiles} doubly exponentially
small in the depth of the construction.

\subsection{Coordinate words, combs and transposition}
\label{subsec:words}
Write $X=M_x$, $Y=M_y$ for the uncentered coordinate maximal operators,
and $M_1$, as before, for the interval operator on $\R$. We use
\begin{equation}\label{eq:basic}
 \max\{Xh,Yh\}\le Mh\le\min\{XYh,YXh\},\qquad
 \mathcal U(h^\theta)\le(\mathcal Uh)^\theta\quad(0<\theta\le1),
\end{equation}
where $\mathcal U$ is any of $X$, $Y$, $M$ or a finite composition of
them. The first inequalities follow by differentiation and iterated
averaging; the second is Jensen's inequality. A \emph{coordinate word} is
a finite composition of the letters $X$ and $Y$. By \eqref{eq:basic} and
monotonicity, every coordinate word $U$ of length $m$ satisfies
\begin{equation}\label{eq:word-full}
 Uh\le M^{(m)}h\qquad(h\ge0).
\end{equation}
Indeed, the case $m=1$ is $Xh,Yh\le Mh$. If $U=ZV$ with
$Z\in\{X,Y\}$ and $V$ of length $m-1$, induction gives
$Uh=Z(Vh)\le M(Vh)\le M(M^{(m-1)}h)=M^{(m)}h$.

Let $W_r^x$ and $W_r^y$ be the alternating words
of length $r$ starting on the left with $X$ and $Y$, respectively;
composition acts from right to left, so the leftmost letter is the last
operator applied. Thus $W_3^x=XYX$ and
$W_3^y=YXY$. For $0\le g\le1$ define the \emph{$x$-profile of length $r$}
\[
 p_r^x(g)=\|W_r^xg\|_{L^\infty([0,1]\times\R)}.
\]
The profile increases with $r$: one has $W_{r+1}^x=W_r^xZ$ for the
appropriate letter $Z$, and $Zg\ge g$ almost everywhere. Note that the
supremum is taken over the whole vertical strip $[0,1]\times\R$ and not
only over $Q$. This is used twice. In the proof of Lemma~\ref{lem:lift}
the profile of $g$ is evaluated at all heights, because the transposed
copies of $g$ are translated by arbitrary amounts. In
Lemma~\ref{lem:bridge} a final vertical maximal average must preserve the
bound.

For integers $N,P\ge2$ put
\begin{equation}\label{eq:comb}
 E_N=\bigcup_{k=N}^{2N-1}[k,k+1]\times[2^k,2^{k+1}],\qquad
 T_Pg=\max_{P\le k<2P}g_k,
\end{equation}
where $g_k(x,y)=g(y/2^k-1,x-k)$ is a transposed, shifted and
vertically stretched copy of $g$. Equivalently, $g_k=g\circ\Phi_k^{-1}$
with $\Phi_k(u,v)=(k+v,2^k(u+1))$, so $\Phi_k$ maps the support of $g$
onto the support of $g_k$. In particular,
\begin{equation}\label{eq:support-copy}
 \operatorname{supp}g\subset[n,3n]\times[0,D]
 \quad\Longrightarrow\quad
 \operatorname{supp}g_k
 \subset[k,k+D]\times[(n+1)2^k,(3n+1)2^k].
\end{equation}
Thus the copies $g_k$, $P\le k<2P$, sit at lacunary heights: each height
meets the vertical ranges of at most two of them. The horizontal
bounding intervals $[k,k+D]$ can overlap. Taking a maximum makes
$T_Pg$ the indicator of the union when $g$ is an indicator, and the
estimates allow overlapping copies.

A change of variables gives
\begin{equation}\label{eq:transpose}
 Ug_k(x,y)=(\widetilde Ug)(y/2^k-1,x-k)
\end{equation}
for every coordinate word $U$, where $\widetilde U$ interchanges $X,Y$
without changing their order. Indeed, translation in $x$ becomes
translation in the second coordinate, and dilation in $y$ becomes
dilation in the first. We apply this observation to each letter in turn.
In particular $\widetilde{W_r^x}=W_r^y$ and $\widetilde{W_r^y}=W_r^x$.

\emph{The basic mechanism.} Already the comb $E_N$ separates two
iterates on $Q$. Almost every horizontal section of $E_N$ has length at
most one and lies in $x\ge N$, so every rectangle average at a point of
$Q$ is small:
$M\one_{E_N}\le1/(N-1)$ on $Q$. On the other hand, a vertical average
from the bottom strip up to a tooth gives $Y\one_{E_N}\ge1/2$ on
$[N,2N]\times[0,1]$, and a further horizontal average then gives
$M^{(2)}\one_{E_N}\ge XY\one_{E_N}\ge1/4$ on $Q$.

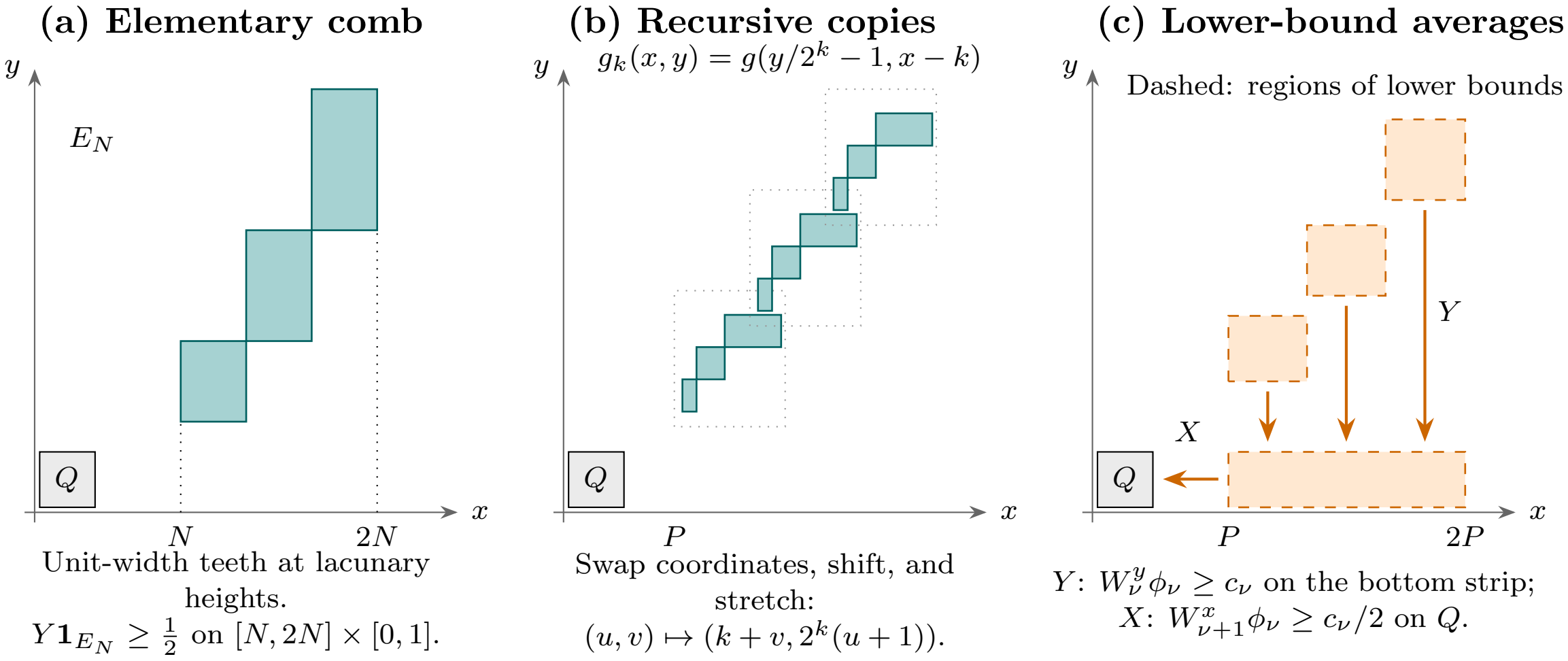
\begin{figure}[htbp]
\centering
\begin{tikzpicture}[x=1cm,y=1cm,scale=.98,
  font=\scriptsize,>=Stealth,
  source/.style={draw=teal!75!black,fill=teal!35,line width=.5pt},
  profile/.style={draw=orange!80!black,fill=orange!18,dashed,line width=.5pt},
  axis/.style={->,draw=black!60,line width=.4pt}]
\begin{scope}
 \node[anchor=west,font=\small\bfseries] at (0,5.05) {(a) Elementary comb};
 \draw[axis] (0,.2)--(4.3,.2) node[right] {$x$};
 \draw[axis] (.1,.1)--(.1,4.6) node[left] {$y$};
 \draw[fill=black!8] (.15,.25) rectangle (.7,.8);
 \node at (.42,.52) {$Q$};
 \draw[source] (1.55,1.1) rectangle (2.2,1.9);
 \draw[source] (2.2,1.9) rectangle (2.85,3.0);
 \draw[source] (2.85,3.0) rectangle (3.5,4.4);
 \node[anchor=west] at (.3,3.9) {$E_N$};
 \node[below] at (1.55,.2) {$N$};
 \node[below] at (3.5,.2) {$2N$};
 \draw[dotted] (1.55,.2)--(1.55,1.1);
 \draw[dotted] (3.5,.2)--(3.5,3.0);
 \node[align=flush center,text width=4.25cm] at (2.1,-.7)
  {Unit-width teeth at lacunary heights.\\$Y\one_{E_N}\ge\tfrac12$ on $[N,2N]\times[0,1]$.};
\end{scope}
\begin{scope}[xshift=5.25cm]
 \node[anchor=west,font=\small\bfseries] at (0,5.05) {(b) Recursive copies};
 \draw[axis] (0,.2)--(4.3,.2) node[right] {$x$};
 \draw[axis] (.1,.1)--(.1,4.6) node[left] {$y$};
 \draw[fill=black!8] (.15,.25) rectangle (.7,.8);
 \node at (.42,.52) {$Q$};
 \foreach \xx/\yy in {1.2/1.05,1.95/2.05,2.7/3.05}{
  \draw[draw=black!40,dotted] (\xx,\yy) rectangle +(1.1,1.35);
  \draw[source] (\xx+.08,\yy+.15) rectangle +(.14,.32);
  \draw[source] (\xx+.22,\yy+.47) rectangle +(.28,.32);
  \draw[source] (\xx+.50,\yy+.79) rectangle +(.56,.32);
 }
 \node[below] at (1.2,.2) {$P$};
 \node[anchor=west] at (.3,4.72) {$g_k(x,y)=g(y/2^k-1,x-k)$};
 \node[align=flush center,text width=4.7cm] at (2.1,-.7)
  {Swap coordinates, shift, and stretch:\\$(u,v)\mapsto(k+v,2^k(u+1))$.};
\end{scope}
\begin{scope}[xshift=10.5cm]
 \node[anchor=west,font=\small\bfseries] at (0,5.05) {(c) Lower-bound averages};
 \draw[axis] (0,.2)--(4.3,.2) node[right] {$x$};
 \draw[axis] (.1,.1)--(.1,4.6) node[left] {$y$};
 \draw[fill=black!8] (.15,.25) rectangle (.7,.8);
 \node at (.42,.52) {$Q$};
 \draw[profile] (1.45,.25) rectangle (3.8,.8);
 \draw[profile] (1.45,1.5) rectangle (2.23,2.15);
 \draw[profile] (2.23,2.35) rectangle (3.01,3.05);
 \draw[profile] (3.01,3.3) rectangle (3.8,4.1);
 \draw[->,thick,orange!80!black] (1.84,1.4)--(1.84,.9);
 \draw[->,thick,orange!80!black] (2.62,2.25)--(2.62,.9);
 \draw[->,thick,orange!80!black] (3.4,3.2)--(3.4,.9);
 \node[fill=white,inner sep=1pt] at (3.65,2.2) {$Y$};
 \draw[->,thick,orange!80!black] (1.35,.53)--(.8,.53);
 \node at (1.05,1.0) {$X$};
 \node[below] at (1.45,.2) {$P$};
 \node[below] at (3.8,.2) {$2P$};
 \node[anchor=west] at (.3,4.42) {Dashed: regions of lower bounds};
 \node[align=flush center,text width=4.7cm] at (2.1,-.7)
  {$Y$: $W_\nu^y\phi_\nu\ge c_\nu$ on the bottom strip;\\$X$: $W_{\nu+1}^x\phi_\nu\ge c_\nu/2$ on $Q$.};
\end{scope}
\end{tikzpicture}
\caption{The elementary comb and its recursion at depth $\nu\ge2$ (schematic).
(a)~The comb $E_N$. (b)~Teal marks the support of $\phi_\nu=T_Pg$, where
$g=\one_{F_{\nu-1}(n,\ldots)}$ is supported in $[n,3n]\times[0,D]$.
Dotted boxes enclose the copies $g_k$, $P\le k<2P$, whose horizontal spans
$[k,k+D]$ can extend beyond $2P$. (c)~The upper and lower dashed boxes mark
$W_{\nu-1}^x\phi_\nu\ge c_{\nu-1}$ and $W_\nu^y\phi_\nu\ge c_\nu$,
respectively, where $c_j=\tfrac12(2/5)^{j-1}$. The arrows show the final
vertical and horizontal averages in Proposition~\ref{prop:arrival}.}
\label{fig:recursion}
\end{figure}

Define $F_1(N)=E_N$ and
$\one_{F_\nu(N_1,\ldots,N_\nu)}=T_{N_1}\one_{F_{\nu-1}(N_2,\ldots,N_\nu)}$.
Since $\one_{E_N}=T_N\one_Q$, this means
$\one_{F_\nu(N_1,\ldots,N_\nu)}=T_{N_1}\cdots T_{N_\nu}\one_Q$: the seed
is obtained from the unit square by $\nu$ applications of comb operators.
The integers $N_1,\ldots,N_\nu\ge2$ are the \emph{branching parameters},
and $\nu$ is the \emph{depth}.
At depth $\nu$, the recursion gives a lower bound at step $\nu+1$.
Suitable choices of the branching parameters keep every earlier full
iterate small. Each $F_\nu$ is a finite union of rectangles, and we
write $\phi_\nu=\one_{F_\nu}$. The outermost
parameter is $N_1$. When the parameters are chosen in
Proposition~\ref{prop:profiles}, $N_\nu$ is chosen first and $N_1$ last,
and each choice depends on the inner parameters already fixed.
The construction and the successive averages giving the lower bound
are illustrated in Figure~\ref{fig:recursion}.

\FloatBarrier

\Needspace{9\baselineskip}
\subsection{The lower bound}\label{subsec:lower}
We begin with the lower bound. It holds for every choice of the
branching parameters, and its proof follows the route shown in
Figure~\ref{fig:recursion}(c). The remaining results of this section show
that the parameters can be chosen so that the $x$-profiles are small
through length $\nu$.

\begin{proposition}\label{prop:arrival}
Let $\nu\ge1$ and $N_1,\ldots,N_\nu\ge2$ be integers, and put
$c_\nu=\frac12(2/5)^{\nu-1}$. Then
\begin{equation}\label{eq:arrival-strip}
 W_\nu^y\one_{F_\nu}\ge c_\nu\quad\hbox{on }[N_1,2N_1]\times[0,1],
 \qquad M^{(\nu+1)}\one_{F_\nu}\ge(2/5)^{\nu+1}\quad\hbox{on }Q.
\end{equation}
\end{proposition}
\begin{proof}
We first prove the strip bound by induction on $\nu$, for arbitrary
branching parameters $N_j\ge2$.
At depth one, fix $N_1\le k<2N_1$ and $x\in[k,k+1]$. The vertical
section of $E_{N_1}$ at $x$ contains $[2^k,2^{k+1}]$. For $y\in[0,1]$,
averaging over $[y,2^{k+1}]$ therefore gives
\[
 Y\phi_1(x,y)
 \ge\frac1{2^{k+1}-y}\int_y^{2^{k+1}}\phi_1(x,v)\,dv
 \ge\frac{2^k}{2^{k+1}-y}\ge\frac12=c_1.
\]
Since the intervals $[k,k+1]$ cover $[N_1,2N_1]$, this proves the
strip bound for $\nu=1$.

For $\nu\ge2$, let
$g=\one_{F_{\nu-1}(N_2,\ldots,N_\nu)}$. By induction,
\[
 W_{\nu-1}^yg\ge c_{\nu-1}
 \quad\hbox{on }[N_2,2N_2]\times[0,1].
\]
The recursive definition gives $\phi_\nu=\max_kg_k$, where
$N_1\le k<2N_1$ and $g_k(x,y)=g(y/2^k-1,x-k)$.
In particular, $\phi_\nu\ge g_k$ for each $k$. Monotonicity and the
transposition identity \eqref{eq:transpose} imply
\[
 W_{\nu-1}^x\phi_\nu(x,y)
 \ge W_{\nu-1}^xg_k(x,y)
 =(W_{\nu-1}^yg)(y/2^k-1,x-k).
\]
The induction hypothesis applies whenever
$y/2^k-1\in[N_2,2N_2]$ and $x-k\in[0,1]$. Thus
\[
 W_{\nu-1}^x\phi_\nu\ge c_{\nu-1}
 \quad\hbox{on }[k,k+1]\times[y_k^-,y_k^+],
\]
where
\[
 y_k^-=(N_2+1)2^k,\qquad y_k^+=(2N_2+1)2^k,
 \qquad y_k^+-y_k^-=N_2\,2^k.
\]
These remote cores, the upper dashed regions in
Figure~\ref{fig:recursion}(c), are regions where the processed profile
$W_{\nu-1}^x\phi_\nu$ is large; they are not additional seed rectangles.
This step uses only $\phi_\nu\ge g_k$, so overlap between copies causes no
difficulty.

Fix $x\in[k,k+1]$ and $y\in[0,1]$. The vertical interval $[y,y_k^+]$
contains $[y_k^-,y_k^+]$. Since $W_\nu^y=YW_{\nu-1}^x$, nonnegativity gives
\begin{align*}
 W_\nu^y\phi_\nu(x,y)
 &\ge\frac1{y_k^+-y}\int_y^{y_k^+}W_{\nu-1}^x\phi_\nu(x,v)\,dv\\
 &\ge c_{\nu-1}\frac{y_k^+-y_k^-}{y_k^+-y}
 =c_{\nu-1}\frac{N_2\,2^k}{(2N_2+1)2^k-y}\\
 &\ge c_{\nu-1}\frac{N_2}{2N_2+1}
 \ge\frac25c_{\nu-1}=c_\nu.
\end{align*}
The last two inequalities use $y\ge0$ and $N_2\ge2$, respectively.
Taking the union over $N_1\le k<2N_1$ proves the strip bound at depth
$\nu$.

For $(x,y)\in Q$, a final horizontal average over $[x,2N_1]$ gives,
since $W_{\nu+1}^x=XW_\nu^y$,
\begin{align*}
 W_{\nu+1}^x\phi_\nu(x,y)
 &\ge\frac1{2N_1-x}\int_x^{2N_1}W_\nu^y\phi_\nu(u,y)\,du\\
 &\ge c_\nu\frac{N_1}{2N_1-x}\ge\frac{c_\nu}{2}.
\end{align*}
Here we used the strip bound on $[N_1,2N_1]\times[0,1]$ and
$x\ge0$. Moreover,
\[
 \frac{c_\nu}{2}=\frac14(2/5)^{\nu-1}\ge(2/5)^{\nu+1},
\]
because $1/4\ge(2/5)^2$.

Finally, applying \eqref{eq:word-full} to $U=W_{\nu+1}^x$ yields
$M^{(\nu+1)}\phi_\nu\ge(2/5)^{\nu+1}$ on $Q$, proving
\eqref{eq:arrival-strip}.
\end{proof}

\subsection{Two one-dimensional lemmas}\label{subsec:one-dim}
In the recursive construction, we need to estimate the contributions
from all copies with a bound independent of their number. The following
elementary lemma gives such a bound for the distant scales.

\begin{lemma}\label{lem:pool}
Let $s>0$, $0<a<b$ and $\lambda\ge0$, let $\mathcal K$ be a finite set of
integers, and put $s_k=s2^k$. For a family $(h_k)_{k\in\mathcal K}$ of
nonnegative functions on $\R$ satisfying
$\operatorname{supp}h_k\subset[as_k,bs_k]$ and
$\int h_k\le\lambda s_k$,
\begin{equation}\label{eq:pool}
 M_1\Big(\sum_kh_k\Big)(t)
 \le(2/b+4/a)\lambda+
       \sum_k\one_{[as_k/2,\,2bs_k]}(t)M_1h_k(t).
\end{equation}
\end{lemma}
\begin{proof}
For any nonempty set $\mathcal F\subset\mathcal K$, put $k_*=\max\mathcal F$.
The lacunarity of the scales gives
\[
 \sum_{k\in\mathcal F}s_k\le s_{k_*}\sum_{j=0}^\infty2^{-j}=2s_{k_*},
 \qquad
 \int_\R\sum_{k\in\mathcal F}h_k\le2\lambda s_{k_*}.
\]
No disjointness of the supports is needed.

Fix $t>0$ and partition $\mathcal K$ into
\[
 \mathcal K_- =\{k\in\mathcal K:s_k<t/(2b)\},\qquad
 \mathcal K_+ =\{k\in\mathcal K:s_k>2t/a\},
\]
and $\mathcal K_0=\mathcal K\setminus(\mathcal K_-\cup\mathcal K_+)$.
Write $H_-=\sum_{k\in\mathcal K_-}h_k$, and define $H_+$ and $H_0$
similarly, with empty sums understood to be zero. By sublinearity,
\[
 M_1\Big(\sum_kh_k\Big)(t)
 \le M_1H_-(t)+M_1H_+(t)+M_1H_0(t).
\]

The small scales are supported below $t/2$, and their total mass is
at most $\lambda t/b$ by the scale-sum estimate above. If an interval
$I\ni t$ captures positive mass of $H_-$, it must reach below $t/2$,
so $|I|\ge t/2$. Hence
\[
 \frac1{|I|}\int_IH_-\le\frac2t\int_\R H_-
 \le\frac{2\lambda}{b}.
\]
The bound is immediate when the integral is zero. Taking the supremum
over $I\ni t$ gives $M_1H_-(t)\le2\lambda/b$.

For the large scales, fix an interval $I\ni t$ with $\int_IH_+>0$,
and let $s_*$ be the largest scale among those $k\in\mathcal K_+$
for which $\int_Ih_k>0$. Since the corresponding support starts at
$as_*$ and $s_*>2t/a$, we have
\[
 |I|\ge as_*-t>as_*/2.
\]
Applying the scale-sum estimate to the indices contributing positive
mass inside $I$ gives $\int_IH_+\le2\lambda s_*$. Consequently,
\[
 \frac1{|I|}\int_IH_+\le\frac{2\lambda s_*}{as_*/2}
 =\frac{4\lambda}{a}.
\]
Intervals capturing no mass satisfy the same bound trivially, so
$M_1H_+(t)\le4\lambda/a$.

The remaining indices satisfy
\[
 t/(2b)\le s_k\le2t/a,
 \qquad\hbox{equivalently}\qquad as_k/2\le t\le2bs_k.
\]
Sublinearity therefore yields
\[
 M_1H_0(t)\le\sum_{k\in\mathcal K_0}M_1h_k(t)
 =\sum_k\one_{[as_k/2,\,2bs_k]}(t)M_1h_k(t).
\]
Combining the three bounds proves \eqref{eq:pool} for $t>0$.

Finally, let $t\le0$. All local indicator terms in \eqref{eq:pool}
vanish. For any interval $I\ni t$ capturing positive mass of
$\sum_kh_k$, let $s_*$ be its largest contributing scale. Then
\[
 |I|\ge as_*-t\ge as_*,\qquad
 \int_I\sum_kh_k\le2\lambda s_*.
\]
Taking the supremum over $I\ni t$ gives
$M_1(\sum_kh_k)(t)\le2\lambda/a$, which is stronger than the required
bound.
\end{proof}

We will also need to control repeated maximal averaging in a single
coordinate. The following estimate shows that smallness of the first
maximal function persists through any fixed number of iterations.

\begin{lemma}\label{lem:line}
For $0\le h\le1$ and integers $\ell\ge1$,
\begin{equation}\label{eq:line}
 M_1^{(2)}h\le11\sqrt{M_1h},\qquad
 M_1^{(\ell)}h\le121(M_1h)^{2^{1-\ell}}.
\end{equation}
\end{lemma}
\begin{proof}
We first record the $L^2$ bound with its constant. For nonnegative
$f\in L^2(\R)$ and $\lambda>0$, write
\[
 f=f\one_{\{f>\lambda/2\}}+f\one_{\{f\le\lambda/2\}}.
\]
The maximal function of the second summand is at most $\lambda/2$.
Sublinearity and the weak $(1,1)$ estimate with constant three, a consequence
of the Vitali covering lemma,
therefore give
\[
 |\{M_1f>\lambda\}|
 \le\frac6\lambda\int_{\{f>\lambda/2\}}f.
\]
The distribution formula and Tonelli's theorem yield
\begin{align*}
 \|M_1f\|_2^2
 &=2\int_0^\infty\lambda|\{M_1f>\lambda\}|\,d\lambda\\
 &\le12\int_0^\infty\int_{\{f>\lambda/2\}}f(x)\,dx\,d\lambda\\
 &=12\int_\R f(x)\int_0^{2f(x)}d\lambda\,dx
 =24\|f\|_2^2.
\end{align*}
Thus $\|M_1\|_{2\to2}\le\sqrt{24}$.

Fix $t\in\R$ and an interval $I\ni t$, and write $3I$ for its
concentric triple. For $z\in I$, consider an averaging interval
$J\ni z$. If $J\subset3I$, its average of $h$ is bounded by
$M_1(h\one_{3I})(z)$. Otherwise $J$ reaches outside $3I$, so
$|J|\ge|I|$. The smallest interval $J'$ containing both $J$ and $t$
then satisfies
\[
 |J'|\le|J|+|t-z|\le|J|+|I|\le2|J|.
\]
Consequently,
\[
 \frac1{|J|}\int_Jh
 \le\frac{|J'|}{|J|}\frac1{|J'|}\int_{J'}h
 \le2M_1h(t).
\]
Taking the supremum over $J\ni z$ gives
\[
 M_1h(z)\le M_1(h\one_{3I})(z)+2M_1h(t).
\]

Put $\tau=M_1h(t)$. Averaging over $I$, applying Cauchy--Schwarz and
then the $L^2$ bound, we obtain
\begin{align*}
 \frac1{|I|}\int_I M_1h
 &\le |I|^{-1/2}\|M_1(h\one_{3I})\|_2+2\tau\\
 &\le\sqrt{24}\,|I|^{-1/2}
                 \left(\int_{3I}h^2\right)^{1/2}+2\tau.
\end{align*}
Since $0\le h\le1$, we have $h^2\le h$. Also, $3I\ni t$, so
$\int_{3I}h\le3|I|\tau$. Taking the supremum over $I\ni t$ therefore gives
\[
 M_1^{(2)}h(t)\le\sqrt{72\tau}+2\tau
 \le(\sqrt{72}+2)\sqrt\tau\le11\sqrt\tau,
\]
where we used $0\le\tau\le1$. This proves the first estimate.

Every iterate $M_1^{(j)}h$ also lies between zero and one. For $\ell\ge2$,
we may thus apply the first estimate to $M_1^{(\ell-2)}h$, obtaining
\[
 M_1^{(\ell)}h\le11\bigl(M_1^{(\ell-1)}h\bigr)^{1/2}.
\]
Repeated substitution yields
\[
 M_1^{(\ell)}h
 \le11^{\sum_{j=0}^{\ell-2}2^{-j}}(M_1h)^{2^{1-\ell}}
 \le121(M_1h)^{2^{1-\ell}},
\]
since the geometric sum is at most two. The case $\ell=1$ is immediate,
completing the proof of \eqref{eq:line}.
\end{proof}

\subsection{The lifting estimate}\label{subsec:lift}
We now give the estimate used at each step of the recursive construction.
Control of the length-$r$ $x$-profile of $g$ gives control of
the length-$(r+1)$ $x$-profile of $T_Pg$, with bounds independent of the
number of copies.

\emph{Proof strategy.} By \eqref{eq:support-copy}, the copy $g_k$ lives at
vertical scale $2^k$ and to the right of $x=P$. We process the word
$W_{r+1}^x$ letter by letter, from right to left, and keep track of what
each copy contributes. A horizontal average treats every height
separately and does not move the copies vertically. At a vertical
average, \eqref{eq:transpose} turns the vertical mass of a processed copy
into a horizontal average of the processed function $g$, which the
hypothesis on the profile of $g$ bounds by a multiple of $\varepsilon$
times the scale $2^k$. Since the scales are lacunary,
Lemma~\ref{lem:pool} shows that the copies whose scale is far from the
height under consideration contribute $O_r(\varepsilon)$ in total,
independently of their number. Only the $O(r)$ copies at comparable
scales have to be kept at each height. At the final horizontal step,
each such term is bounded by iterates of the interval maximal operator
applied to $\one_{[k,k+D]}$. These iterates are small on $[0,1]$ when
$P$ is large compared with $D$, and the bounded number of terms gives
smallness on the whole strip $[0,1]\times\R$.

\begin{lemma}\label{lem:lift}
Suppose $0\le g\le1$ is supported in $[n,3n]\times[0,D]$, where
$n\ge2$ and $D>0$. Let $r\ge1$ be an integer and suppose
$p_r^x(g)\le\varepsilon$ with $0<\varepsilon\le1$.
Set $C_r=2r+\frac{16}{3}(4^r-1)$ and $\kappa_r=2r+3$.
For any integer $P\ge D+2$, the function $f=T_Pg$ satisfies
\begin{equation}\label{eq:lift-x}
 p_{r+1}^x(f)\le C_r\varepsilon+
              121\kappa_r\bigl(D/(P-1)\bigr)^{2^{-r}}.
\end{equation}
Its support lies in $[P,3P]\times[0,(3n+1)2^{2P}]$.
\end{lemma}
\begin{proof}
Throughout the proof, sums over $k$ run over $P\le k<2P$.

\emph{Step 0: notation.} Since $W_{r+1}^x=XW_r^y$, we first apply
$W_r^y$ from right to left and then one further $X$. For $0\le j\le r$
let $U_j$ be the word formed by the $j$ rightmost letters of $W_r^y$,
with $U_0$ the identity and $U_r=W_r^y$. Passing from $U_j$ to $U_{j+1}$
applies one more letter on the left; we call this an $X$ step or a $Y$
step according to that letter. For example, if $r=3$ then $W_3^y=YXY$,
\[
 U_1=Y,\qquad U_2=XY,\qquad U_3=YXY,
\]
and the steps are $Y$, $X$, $Y$. Let $\sigma_j$ be the number of letters
$X$ in $U_j$, and let $M_1^{(0)}$ be the identity. Put
\[
 a_j=2^{-j},\qquad b_j=2^{j+2},\qquad
 J_{k,j}=[a_jn2^k,\,b_jn2^k].
\]
The intervals $J_{k,j}$ increase with $j$.

\emph{Step 1: the invariant.} For $0\le j\le r$ we construct constants
$B_j\ge0$ and functions $h_{k,j}\ge0$ with the following properties.
\begin{enumerate}
\item[\textup{(I1)}] $U_jf\le B_j+\sum_kh_{k,j}$.
\item[\textup{(I2)}] $h_{k,j}\le U_jg_k$.
\item[\textup{(I3)}] $h_{k,j}(x,y)\le M_1^{(\sigma_j)}\one_{[k,k+D]}(x)$.
\item[\textup{(I4)}] $h_{k,j}(x,y)=0$ unless $y\in J_{k,j}$.
\end{enumerate}
Thus $U_jf$ is bounded by a constant plus one vertically localized term
for each copy. Each property has its own purpose. The bound (I2) gives
the vertical mass estimate needed for Lemma~\ref{lem:pool}. The bound
(I3) depends on $x$ alone and gives the smallness on the strip at the
end. The localization (I4) is the support hypothesis of
Lemma~\ref{lem:pool} and bounds the number of copies that contribute at a
given height.

\emph{Step 2: the start.} Take $B_0=0$ and $h_{k,0}=g_k$. Then (I1) holds
because $f=\max_kg_k\le\sum_kg_k$, and (I2) is trivial. By
\eqref{eq:support-copy},
\[
 \operatorname{supp}g_k
 \subset[k,k+D]\times[(n+1)2^k,(3n+1)2^k].
\]
Since $g_k\le1$ and $\sigma_0=0$, this gives (I3). Since $3n+1\le4n$,
the vertical interval lies in $J_{k,0}=[n2^k,4n2^k]$, which is (I4).

\emph{Step 3: an $X$ step.} Suppose the properties hold for $j<r$ and
the next letter is $X$. Set
\[
 h_{k,j+1}=Xh_{k,j},\qquad B_{j+1}=B_j.
\]
Sublinearity gives
$U_{j+1}f=X(U_jf)\le B_j+\sum_kXh_{k,j}$, which is (I1). Monotonicity
gives $Xh_{k,j}\le XU_jg_k=U_{j+1}g_k$, which is (I2). The bound in (I3)
depends only on $x$, so applying $X$ to it gives
\[
 Xh_{k,j}(x,y)\le M_1^{(\sigma_j+1)}\one_{[k,k+D]}(x),
\]
and $\sigma_{j+1}=\sigma_j+1$. Horizontal averaging leaves the vertical
support unchanged, and $J_{k,j}\subset J_{k,j+1}$, so (I4) persists. The
constant does not increase.

\emph{Step 4: the mass of a processed copy.} Suppose that $j<r$ and that
the next letter is $Y$. We claim that for almost every $x\in\R$ and
every $k$,
\begin{equation}\label{eq:mass}
 \int_{J_{k,j}}U_jg_k(x,y)\,dy\le b_jn2^k\varepsilon.
\end{equation}
Since the next letter is $Y$, alternation gives $U_j=W_j^x$ if $j\ge1$.
Put $H_j=\widetilde{U_j}g$, that is, $H_j=W_j^yg$ for $j\ge1$ and
$H_0=g$. The transposition identity \eqref{eq:transpose} gives
\begin{equation}\label{eq:processed-copy}
 U_jg_k(x,y)=H_j(y/2^k-1,\,x-k),\qquad XH_j=W_{j+1}^xg.
\end{equation}
Since profiles increase with their length and $j+1\le r$, the hypothesis
$p_r^x(g)\le\varepsilon$ implies $XH_j\le\varepsilon$ almost everywhere
on $[0,1]\times\R$. By Fubini's theorem there is a null set of $v\in\R$
outside which $XH_j(t_0,v)\le\varepsilon$ for almost every $t_0\in[0,1]$.
Fix such a $v$ and such a $t_0$, and let $\Gamma$ be the smallest
interval containing both $[a_jn-1,b_jn-1]$ and $t_0$. As $a_jn-1\ge-1$
and $b_jn-1\ge1$, we have $\Gamma\subset[-1,b_jn-1]$ and
$|\Gamma|\le b_jn$. Since $t_0\in\Gamma$,
\[
 \int_{a_jn-1}^{b_jn-1}H_j(u,v)\,du
 \le\int_\Gamma H_j(u,v)\,du
 \le |\Gamma|\,XH_j(t_0,v)\le b_jn\varepsilon.
\]
The substitution $u=y/2^k-1$ maps $J_{k,j}$ onto $[a_jn-1,b_jn-1]$.
Taking $v=x-k$ in \eqref{eq:processed-copy}, we obtain
\[
 \int_{J_{k,j}}U_jg_k(x,y)\,dy
 =2^k\int_{a_jn-1}^{b_jn-1}H_j(u,x-k)\,du
 \le b_jn2^k\varepsilon
\]
whenever $x-k$ lies outside the null set. This holds for almost every
$x$, simultaneously for the finitely many $k$, and proves \eqref{eq:mass}.
Note that $v=x-k$ ranges over the whole line. This is where the profile
of $g$ is needed on the whole strip $[0,1]\times\R$.

\emph{Step 5: a $Y$ step.} Suppose the properties hold for $j<r$ and
the next letter is $Y$. By (I2), (I4) and \eqref{eq:mass},
\[
 \int_\R h_{k,j}(x,y)\,dy\le b_jn2^k\varepsilon
\]
for almost every $x$. We can therefore apply Lemma~\ref{lem:pool} on
almost every vertical fibre, with $s_k=n2^k$, $a=a_j$, $b=b_j$ and
$\lambda=b_j\varepsilon$. Because
\[
 (2/b_j+4/a_j)b_j=2+2^{2j+4},\qquad
 [a_jn2^k/2,\,2b_jn2^k]=J_{k,j+1},
\]
the lemma gives
\[
 Y\Big(\sum_kh_{k,j}\Big)
 \le(2+2^{2j+4})\varepsilon
       +\sum_k\one_{J_{k,j+1}}(y)\,Yh_{k,j}.
\]
Set
\[
 h_{k,j+1}=\one_{J_{k,j+1}}(y)\,Yh_{k,j},\qquad
 B_{j+1}=B_j+(2+2^{2j+4})\varepsilon.
\]
Sublinearity now gives (I1), and the cutoff gives (I4). The cutoff only
decreases each term, so monotonicity gives
$h_{k,j+1}\le Y(U_jg_k)=U_{j+1}g_k$, which is (I2). Finally, $Y$
preserves an upper bound that depends only on $x$, and
$\sigma_{j+1}=\sigma_j$, so (I3) persists.

\emph{Step 6: the constant.} By Steps~3 and~5,
$B_{j+1}-B_j\le(2+2^{2j+4})\varepsilon$ for every $0\le j<r$, with no
increase at $X$ steps. Since $B_0=0$,
\begin{equation}\label{eq:background}
 B_r\le\varepsilon\sum_{j=0}^{r-1}(2+2^{2j+4})
 =\left(2r+\frac{16}{3}(4^r-1)\right)\varepsilon
 =C_r\varepsilon.
\end{equation}

\emph{Step 7: the final $X$ and the strip estimate.} Applying $X$ to
(I1) for $j=r$ gives
\[
 W_{r+1}^xf=XW_r^yf\le B_r+\sum_kXh_{k,r}.
\]
By (I4), $Xh_{k,r}(x,y)$ vanishes unless $y\in J_{k,r}$. At a fixed
height $y>0$, membership in $J_{k,r}$ requires
\[
 \log_2\frac{y}{b_rn}\le k\le\log_2\frac{y}{a_rn}.
\]
This interval has length $\log_2(b_r/a_r)=2r+2$, so it contains at
most $\kappa_r=2r+3$ integers. For $y\le0$ no term contributes.

By (I3), $Xh_{k,r}(x,y)\le M_1^{(\sigma_r+1)}\one_{[k,k+D]}(x)$. For
$x\in[0,1]$, an interval through $x$ capturing positive mass of
$\one_{[k,k+D]}$ has length at least $k-x\ge P-1$, while the captured
mass is at most $D$. Hence
\[
 M_1\one_{[k,k+D]}(x)\le\frac{D}{P-1}=:\rho<1,
\]
since $P\ge D+2$. Applying Lemma~\ref{lem:line} with
$\ell=\sigma_r+1\ge1$, we get for $x\in[0,1]$
\[
 Xh_{k,r}(x,y)\le121\rho^{2^{-\sigma_r}}
              \le121\rho^{2^{-r}}.
\]
The last inequality uses $\sigma_r\le r$ and $0<\rho<1$.
Summing at most $\kappa_r$ terms and using \eqref{eq:background}
proves \eqref{eq:lift-x}.

\emph{Step 8: the support.} By \eqref{eq:support-copy}, together with
$P\le k\le2P-1$ and $D\le P-2$,
\[
 k+D\le3P-3,\qquad (3n+1)2^k\le(3n+1)2^{2P}.
\]
Since $f=\max_kg_k$, this proves the stated support bound.
\end{proof}

\subsection{Choice of the parameters}\label{subsec:parameters}
We can now choose the branching parameters recursively to make the
$x$-profile at the construction depth arbitrarily small. We will use this
bound below to control the early full maximal iterates.

\begin{proposition}\label{prop:profiles}
For each $\nu\ge1$ and $0<\eta\le1$, the branching parameters can be
chosen so that $\phi_\nu=\one_{F_\nu}$ is supported in
$[N_1,3N_1]\times[0,D_\nu]$ for some finite $D_\nu$, and
$p_\nu^x(\phi_\nu)\le\eta$.
\end{proposition}
\begin{proof}
We argue by induction on $\nu$, for every tolerance $0<\eta\le1$.
For $\nu=1$, almost every horizontal section of $E_{N_1}$ is either empty
or a single interval $[k,k+1]$ with $k\ge N_1$. The exceptional heights
are the finitely many endpoints of the vertical intervals.
If $x\in[0,1]$, an interval through $x$ capturing positive mass of
$\one_{[k,k+1]}$ has length at least $k-x\ge N_1-1$, while the captured
mass is at most one. Consequently,
\[
 p_1^x(\one_{E_{N_1}})\le\frac1{N_1-1}\le\eta
\]
once the integer $N_1$ is chosen so that $N_1\ge1+1/\eta$.
Moreover,
\[
 E_{N_1}\subset[N_1,2N_1]\times[0,2^{2N_1}]
 \subset[N_1,3N_1]\times[0,D_1],\qquad D_1=2^{2N_1}.
\]

Now let $\nu\ge2$, put $r=\nu-1$, and assume the assertion at depth $r$.
Choose the smaller tolerance
\[
 \varepsilon=\frac{\eta}{2C_r}.
\]
Since $C_r\ge1$, we have $0<\varepsilon\le1$, so the induction
hypothesis applies. It gives branching parameters $N_2,\ldots,N_\nu$
for which the inner seed
\[
 g=\one_{F_{\nu-1}(N_2,\ldots,N_\nu)}
\]
satisfies
\[
 p_r^x(g)\le\varepsilon,\qquad
 \operatorname{supp}g\subset[n,3n]\times[0,D],
\]
where $n=N_2\ge2$ and $D>0$ is finite. Thus $g$ satisfies the
hypotheses of Lemma~\ref{lem:lift}.

Keep these inner parameters fixed and choose the outer parameter $P$.
Lemma~\ref{lem:lift} gives, for $P\ge D+2$,
\[
 p_{r+1}^x(T_Pg)\le\eta/2+
                  121\kappa_r\bigl(D/(P-1)\bigr)^{2^{-r}}.
\]
To make the last term at most $\eta/2$, choose an integer
\[
 P\ge\max\left\{D+2,
       1+D\left(\frac{242\kappa_r}{\eta}\right)^{2^r}\right\}.
\]
This ensures $\bigl(D/(P-1)\bigr)^{2^{-r}}\le\eta/(242\kappa_r)$.
All quantities in the choice of $P$ are fixed and finite. In particular,
$C_r$ and $\kappa_r$ are independent of $P$, so increasing $P$ decreases
the remaining error without changing $C_r\varepsilon$.

Set $N_1=P$. By the recursive definition,
\[
 \phi_\nu=T_Pg=\one_{F_\nu(N_1,\ldots,N_\nu)};
\]
the maximum of the copied indicators is the indicator of their union,
regardless of overlap. Since $r+1=\nu$, the preceding estimates give
$p_\nu^x(\phi_\nu)\le\eta/2+\eta/2=\eta$.
The support conclusion of Lemma~\ref{lem:lift} gives
\[
 \operatorname{supp}\phi_\nu
 \subset[N_1,3N_1]\times[0,D_\nu],\qquad
 D_\nu=(3n+1)2^{2P}<\infty.
\]
This completes the induction.
\end{proof}

\section{From strip profiles to full iterates}\label{sec:bridge}
The construction controls the profile $p_\nu^x$ at depth $\nu$. To pass
from this profile to full iterates, we compare $XM^{(k-1)}$ with the
alternating word $W_k^x$, at the cost of the power $2^{-(k-1)}$. The
comparison holds on the whole vertical strip $[0,1]\times\R$, so a final
vertical maximal average preserves it; this is the second reason for
defining the profiles on whole strips. The loss in the exponent is
absorbed by choosing the tolerance in Proposition~\ref{prop:profiles}
doubly exponentially small in $\nu$.

\begin{lemma}\label{lem:bridge}
For $0\le f\le1$ and integers $r\ge1$, $j\ge0$,
\begin{equation}\label{eq:word}
 W_r^iM^{(j)}f\le121(W_{r+j}^if)^{2^{-j}},\qquad i\in\{x,y\}.
\end{equation}
If $\nu\ge1$ is an integer and $p_\nu^x(f)\le\eta$ with $0<\eta\le1$, then
on $[0,1]\times\R$
\begin{equation}\label{eq:full}
 M^{(k)}f\le121\eta^{2^{-(k-1)}}\qquad(1\le k\le \nu).
\end{equation}
\end{lemma}
\begin{proof}
For $0\le h\le1$, write
$W_r^i=VZ$, where
$Z\in\{X,Y\}$ is the rightmost letter and $V$ is the remaining word;
when $r=1$, $V$ is the identity. Let $\bar Z$ be the other coordinate
operator. By \eqref{eq:basic}, $Mh\le Z\bar Zh$, so monotonicity gives
\[
 W_r^iMh=VZ(Mh)\le VZ^{(2)}\bar Zh.
\]
Since $0\le\bar Zh\le1$, the first estimate in Lemma~\ref{lem:line},
applied on coordinate fibres, yields
\[
 Z^{(2)}(\bar Zh)\le11(Z\bar Zh)^{1/2}.
\]
Using monotonicity, positive homogeneity and Jensen's inequality for
$V$, we obtain
\[
 W_r^iMh\le11V((Z\bar Zh)^{1/2})
 \le11(VZ\bar Zh)^{1/2}=11(W_{r+1}^ih)^{1/2}.
\]
The last identity follows because appending $\bar Z$ on the right
extends the alternating word by one letter.

Every full maximal iterate of $f$ remains between zero and one. For
$j\ge1$, we may therefore apply the preceding bound to
$h=M^{(j-1)}f$, giving
\[
 W_r^iM^{(j)}f
 \le11\bigl(W_{r+1}^iM^{(j-1)}f\bigr)^{1/2}.
\]
Repeating this replacement removes all $j$ full maximal operators and
gives
\[
 W_r^iM^{(j)}f
 \le11^{\sum_{\mu=0}^{j-1}2^{-\mu}}(W_{r+j}^if)^{2^{-j}}
 \le121(W_{r+j}^if)^{2^{-j}},
\]
since the geometric sum is at most two. For $j=0$, the estimate is
immediate. This proves \eqref{eq:word}, with a constant independent
of both $r$ and $j$.

For $1\le k\le \nu$, take $r=1$, $i=x$ and $j=k-1$ in \eqref{eq:word}.
Since $p_k^x(f)\le p_\nu^x(f)\le\eta$, we have
\[
 XM^{(k-1)}f\le121(W_k^xf)^{2^{-(k-1)}}
 \le121\eta^{2^{-(k-1)}}\quad\hbox{on }[0,1]\times\R.
\]
By Fubini, for almost every $x\in[0,1]$ this bound holds for almost
every point on the vertical line at $x$. The operator $Y$ averages
along that line and preserves the bound. Thus
$M^{(k)}f\le YXM^{(k-1)}f$ by \eqref{eq:basic}, giving \eqref{eq:full}.
\end{proof}

\begin{proof}[Proof of Proposition~\ref{prop:seeds}]
Fix $A\ge2$ and $m\ge2$. Set $\nu=m-1$ and
$\eta=(121A^m)^{-2^{\nu-1}}$, so $0<\eta\le1$.
Apply Proposition~\ref{prop:profiles} at depth $\nu$ with this tolerance
and denote the resulting indicator by $f_m$. Its support starts at
$x=N_1\ge2$, so $f_m=0$ on $Q$. Since $p_\nu^x(f_m)\le\eta$,
Lemma~\ref{lem:bridge} gives, for every $1\le k\le \nu=m-1$,
\[
 M^{(k)}f_m\le121\eta^{2^{-(k-1)}}
 \le121\eta^{2^{-(\nu-1)}}=A^{-m}\quad\hbox{on }Q.
\]

The lower bound arrives one step later. Proposition~\ref{prop:arrival}
holds for every choice of branching parameters, so it applies to the
same seed and gives
\[
 M^{(m)}f_m=M^{(\nu+1)}f_m\ge(2/5)^{\nu+1}=(2/5)^m
 \quad\hbox{on }Q.
\]
By construction, $f_m$ is the indicator of a finite union of rectangles.
The positive lower bound ensures that this union has positive measure.
Thus all assertions in \eqref{eq:seeds} hold.
\end{proof}

\section{Uniform \texorpdfstring{$A_2$}{A2} decomposition}\label{sec:a2}

\begin{proof}[Proof of Proposition~\ref{prop:a2-decomposition}]
\emph{Reduction to $\R^d$.}
Let $w\in A_2(\cR_\cD)$. If $\cD=\mathbb T^d$, lift $w$ periodically to
$\R^d$. For each Euclidean rectangle, use the whole circle for sides of
length at least one and project the shorter sides to arcs. For a side of
length $\ell\ge1$, partition the interval into $\lfloor\ell\rfloor$
consecutive unit intervals and a remainder of length less than one. Each
unit interval has the same integral as the whole circle, and for a
nonnegative periodic integrand the remainder contributes at most one more
such integral. Since $(\lfloor\ell\rfloor+1)/\ell\le2$, applying this
estimate in each coordinate bounds the Euclidean average by at most
$2^d$ times the average on the resulting torus rectangle. Applying this
to $w$ and $w^{-1}$ shows that the lifted weight belongs to rectangular
$A_2$ on $\R^d$.

\emph{A bounded approximant.}
In either case, work on $\R^d$ and put $F=\log w$, which is locally
integrable since $w$ and $w^{-1}$ are. On each rectangle $R$, Jensen's
inequality gives $\langle e^{\pm(F-F_R)}\rangle_R\ge1$, and
the product of these two averages is
$\langle w\rangle_R\langle w^{-1}\rangle_R\le[w]_{A_2}$, with the
characteristic taken on $\R^d$. Hence each of the two averages is at
most $[w]_{A_2}$, and $e^{|t|}\le e^t+e^{-t}$ gives
\[
 \sup_R\bigl\langle e^{|F-F_R|}\bigr\rangle_R\le 2[w]_{A_2}<\infty.
\]
For $d>1$ and each $\alpha>0$ with
$\sup_R\langle e^{\alpha|F-F_R|}\rangle_R<\infty$, the rectangular
Garnett--Jones theorem \cite[Theorem~1.1]{NSRectangles} gives a real
$b\in L^\infty(\R^d)$ such that the rectangular mean absolute
oscillation of $F-b$ is at most $C_d/\alpha$.
We apply this at $\alpha=1$. For $d=1$, the classical distance estimate
\cite{GJ} gives the corresponding bound. In either case we can choose
a real $b\in L^\infty(\R^d)$ and a dimensional constant $c_d$ such that
\[
 \sup_R\bigl\langle|(F-b)-(F-b)_R|\bigr\rangle_R\le c_d .
\]

\emph{Periodicity.}
In the periodic case, let $b_\ell$ be the average of $b(\,\cdot+k)$ over
$k\in\{-\ell,\ldots,\ell\}^d$. Since $F$ is periodic, $F-b_\ell$ is the
corresponding average of translates of $F-b$, so by convexity it satisfies
the same oscillation bound $c_d$. The sequence $(b_\ell)$ lies in the
closed ball of radius $\|b\|_\infty$ in $L^\infty(\R^d)$, which is weak-*
compact and, since $L^1(\R^d)$ is separable, weak-* metrizable. Let $b_*$
be a weak-* limit of a subsequence. For each rectangle $R$ and each
real-valued $h\in L^1(R)$,
\[
 \frac1{|R|}\int_R|h-h_R|
 =\sup_{\substack{\psi\in L^\infty(R;\R)\\\|\psi\|_\infty\le1}}
      \frac1{|R|}\int_R h\,(\psi-\psi_R).
\]
With $h=F-b$, each expression on the right is an affine function of $b$
that is weak-* continuous, since $(\psi-\psi_R)\one_R\in L^1$. A supremum
of such functions is weak-* lower semicontinuous. Hence the mean
oscillation of the residual is weak-* lower semicontinuous in $b$, and
$F-b_*$ satisfies the same bound $c_d$. Moreover, for each unit
coordinate vector $e_i$, the averages defining $b_\ell(\,\cdot+e_i)$ and
$b_\ell$ differ only in the two extreme layers $k_i=\ell+1$ and
$k_i=-\ell$, so
\[
 \|b_\ell(\,\cdot+e_i)-b_\ell\|_\infty
 \le\frac{2\|b\|_\infty}{2\ell+1}\longrightarrow0
 \qquad(\ell\to\infty).
\]
Hence $b_*$ is periodic. Replace $b$ by $b_*$.

\emph{The factorization.}
For $G=F-b$, the rectangular John--Nirenberg inequality
\cite[Section~9]{NSRectangles} gives dimensional constants
$0<\delta_2\le1$ and $B<\infty$ with
$\sup_R\langle e^{\delta_2|G-G_R|}\rangle_R\le B$.
In the periodic case this also bounds the averages on products of arcs,
which lift to Euclidean rectangles. Set $u=e^{\delta_2G}$ and
$\varphi=e^{\delta_2b}$. Then
$w^{\delta_2}=u\varphi$, $[u]_{A_2}\le B^2$, and
$\varphi,\varphi^{-1}\in L^\infty(\cD)$.
\end{proof}

\subsection{Decomposition for cube and rectangle bases}
\label{subsec:cubes-rectangles}

On $\mathbb T^d$, cubes are products of arcs of equal length, including
the whole torus. The Euclidean cube and strong maximal operators are
bounded on $L^2(w)$ for their respective $A_2$ classes \cite{GCRF}.
The averaging estimate at the start of Section~\ref{sec:a2} lifts
torus $A_2$ weights to Euclidean $A_2$ weights for both bases. For
cubes, sides of length at most one project to equal arcs, and larger
cubes are compared with the whole torus. Each torus testing set through
a point of $[0,1)^d$ lifts to a Euclidean testing set inside $[-1,2]^d$,
so applying the Euclidean bound to the periodic input truncated to
that cube gives the torus weighted bound.

The maximal bounds on $L^2(w)$ and $L^2(w^{-1})$ give Jones factorization
$w=w_1/w_2$
with $w_i\in A_1$ \cite{Rubio}. On the torus, the Rubio de Francia
iteration uses the torus maximal operator directly. If $A_1$ decomposition
holds, take $w_i^\delta=u_i\varphi_i$ with a common $\delta$ and $[u_i]_{A_1}\le C$. Then
$w^\delta=(u_1/u_2)(\varphi_1/\varphi_2)$, with bounded second factor
and reciprocal. On every testing set $R$,
$\langle u_i\rangle_R\le C\operatorname*{ess\,inf}_R u_i$, so
$[u_1/u_2]_{A_2}\le C^2$. Thus $A_1$ decomposition implies $A_2$
decomposition \cite[Proposition~3.2]{NS}.

Cubes on $\R^d$ have the $A_1$-decomposition property by the
Coifman--Rochberg theorem \cite{CR,NS}. The same argument works on
$\mathbb T^d$. If $w$ is a torus cube $A_1$ weight, write
$\widetilde w$ for its periodic lift and $M_{{\rm cub},\mathbb T^d}$
for the torus cube maximal operator. The averaging estimate gives
\[
 M_{\rm cub}\widetilde w(x)
 \le 2^d M_{{\rm cub},\mathbb T^d}w(x\bmod\mathbb Z^d).
\]
Hence $\widetilde w$ is a Euclidean cube $A_1$ weight. For any fixed
$0<\theta<1$,
$(M_{\rm cub}\widetilde w)^\theta$ has a uniform Euclidean cube $A_1$
bound by Coifman--Rochberg. This function is periodic, so it has the
same bound on torus cubes, which lift to Euclidean cubes. It is
comparable to $\widetilde w^\theta$ by the Euclidean $A_1$ inequality
for $\widetilde w$, giving the torus $A_1$ decomposition. The Jones
factorization argument above supplies $A_2$ decomposition on both cube
bases.

\section{Equivalence of the \texorpdfstring{$\Delta$}{Delta} condition and
\texorpdfstring{$A_1$}{A1} decomposition}\label{sec:equivalence}
The equivalence was proved for Euclidean structured bases in
\cite[Theorem~4.3]{NS}. The same proof applies to rectangle bases on the
torus. We include it here for completeness.

\begin{lemma}\label{lem:delta-equivalence}
Let $\cD=\R^d$ or $\cD=\mathbb T^d$. If the $\Delta$ condition holds with
constants $\Lambda$ and $\delta$, then the $A_1$-decomposition property
holds with the same $\delta$ and $C=2\Lambda$. Conversely, if the
$A_1$-decomposition property holds with constants $\delta$ and $C$, then
the $\Delta$ condition holds with the same $\delta$ and every integer
$\Lambda>C$.
\end{lemma}
\begin{proof}
Assume the $\Delta$ condition and let $w\in A_1(\cR_\cD)$. Put
\[
 u=\sum_{m=0}^\infty(2\Lambda)^{-m}M^{(m)}(w^\delta).
\]
Jensen's inequality gives $M^{(m)}(w^\delta)\le[w]_{A_1}^{m\delta}w^\delta$
for every $m$. Using this bound for $m<m_0(w)$ and the $\Delta$ bound for
$m\ge m_0(w)$, we obtain
\[
 w^\delta\le u\le C_ww^\delta,\qquad
 C_w=\sum_{0\le m<m_0(w)}\left(\frac{[w]_{A_1}^{\delta}}{2\Lambda}\right)^{m}
     +\sum_{m\ge m_0(w)}2^{-m}<\infty.
\]
Thus $\varphi=w^\delta/u$ satisfies $C_w^{-1}\le\varphi\le1$. Tonelli's
theorem on each averaging rectangle gives
\[
 Mu\le\sum_{m=0}^\infty(2\Lambda)^{-m}M^{(m+1)}(w^\delta)
 =2\Lambda(u-w^\delta)\le2\Lambda u,
\]
so $[u]_{A_1}\le2\Lambda$.

Conversely, let $w\in A_1(\cR_\cD)$ and $w^\delta=u\varphi$ with
$[u]_{A_1}\le C$ and $c_1\le\varphi\le c_2$. Lemma~\ref{lem:comparable}
and $G_m(u)\le[u]_{A_1}^m$ give
\[
 M^{(m)}(w^\delta)\le\frac{c_2}{c_1}\,C^m\,w^\delta\qquad(m\ge1).
\]
If $\Lambda>C$ is an integer, then $(c_2/c_1)C^m\le\Lambda^m$ for all
sufficiently large $m$, which is the eventual bound required by the
$\Delta$ condition.
\end{proof}

\section*{Acknowledgment}
ChatGPT 6 Astra was used under the authors' direction in developing the
construction. AI tools also assisted with
proof review and editing.

\end{document}